\documentclass[12pt]{elsarticle}
\usepackage[utf8]{inputenc}
\usepackage{amsmath}
\usepackage{amssymb}
\usepackage{newtxtext}
\usepackage{newtxmath}
\usepackage{microtype}
\usepackage{xcolor}
\usepackage{graphicx}
\usepackage{enumerate}
\usepackage{bbold}
\usepackage{xfrac}
\makeatletter
\def\ps@pprintTitle{%
 \let\@oddhead\@empty
 \let\@evenhead\@empty
 \def\@oddfoot{\centerline{\thepage}}%
 \let\@evenfoot\@oddfoot}
\makeatother

\newtheorem{thm}{Theorem}[section]

\newtheorem{lemma}{Lemma}[section]

\newtheorem{prop}{Proposition}[section]

\newtheorem{conjecture}{Conjecture}[section]

\usepackage{amssymb}

\begin{document}
\begin{frontmatter}

\title{Linear Stability in the Finite-Dimensional $P_\lambda$ Problem near $\lambda=1$}

 \author[label1]{Beata~Deregowska}
 
 \author[label4]{Barbara~Lewandowska \footnote{B.L. is partially supported by National Science Center (NCN) grant no. 2025/09/X/ST1/01604 }}

 \address[label1]{Institute of Mathematics\\
University of the National Education Commission, Podchorazych~2, Krakow, 30-084, Poland}
\address[label4]{Faculty of Mathematics and Computer Science\\
Jagiellonian University, Lojasiewicza~6, Krakow, 30-348, Poland}



\begin{abstract}
Let $V$ be an $n$-dimensional real Banach space with absolute
projection constant at most $1+\varepsilon$, where
$0\leq\varepsilon<1/21$. We show that
$$
d(V,\ell_\infty^n)\leq 1+\frac{22\varepsilon}{1-21\varepsilon}.
$$
This gives a dimension-independent linear rate in Zippin's stability
theorem. The linear order is optimal, since
$d(V,\ell_\infty^n)\geq\lambda(V)$ and $\lambda(V)$ can
approach one from above. The proof combines
a selection argument for contact points of John's ellipsoid with
a projection estimate for subspaces of $\ell_\infty^N$. We also
disprove Makeev's conjecture that every $n$-dimensional real normed
space contains $n$ unit vectors all of whose pairwise sums and
differences have norm $\sqrt2$. Our counterexamples can be chosen
arbitrarily close to Euclidean space in each dimension $n\geq3$.
\end{abstract}




\end{frontmatter}
\clearpage

\section{Introduction}

Our purpose is to estimate how close a finite-dimensional Banach
space $V$ is to $\ell_\infty^{\dim V}$ when its absolute projection
constant is close to one. We seek an explicit bound that is uniform
in the dimension.

Throughout the paper, all Banach spaces are real. Let $V$ be a nonzero
finite-dimensional subspace of a Banach space $X$. A bounded linear
operator $P:X\to V$ is a projection onto $V$ if
$P|_V=\mathrm{id}_V$. The relative projection constant is defined by
$$
\lambda(V,X)=\inf\{\|P\|:P:X\to V\text{ is a projection}\}.
$$
The absolute projection constant of $V$ is
$$
\lambda(V)=\sup\{\lambda(I(V),X):I:V\to X
\text{ is an isometric embedding}\},
$$
where the supremum is taken over all Banach spaces $X$ and all such
embeddings. We refer to \cite{Wojtaszczyk} for background on projection
constants.

For two finite-dimensional Banach spaces $V$ and $W$ of the same
dimension, their Banach--Mazur distance is
$$
d(V,W)=\inf\{\|T\|\,\|T^{-1}\|:T:V\to W
\text{ is an isomorphism}\}.
$$
If $\dim V=n$, the injectivity of $\ell_\infty^n$ gives
\begin{equation*}
\lambda(V)\leq d(V,\ell_\infty^n).
\end{equation*}
Indeed, by the Hahn--Banach theorem, every isomorphism
$T:V\to\ell_\infty^n$ extends to any Banach superspace of $V$ with
the same norm. Composing the extension with $T^{-1}$ gives a projection
onto $V$. The classical
characterization of finite-dimensional injective spaces shows that
$\lambda(V)=1$ if and only if $d(V,\ell_\infty^n)=1$, see e.g.
\cite{Nachbin,Goodner,Kelley, Kobos}.

Zippin proved that small absolute projection constants force the
Banach--Mazur distance to the corresponding $\ell_\infty$-space to be
close to one, uniformly over finite-dimensional spaces
\cite{ZippinPlambda,ZippinCorrection}. His proof uses almost disjoint
vectors in ranges of projections of small norm on $\ell_1^N$
\cite{ZippinRange}. A quantitative estimate, recorded
in \cite[p.~809]{GKL} with reference to Zippin and Bernau, states that
if $\lambda(V)\leq1+\varepsilon$ and $0<\varepsilon<17^{-8}$, then
$$
d(V,\ell_\infty^{\dim V})
\leq
\frac{1+6\varepsilon^{1/8}}
{(1-6\varepsilon^{1/8})(1-17\varepsilon^{1/8})}.
$$
The following theorem improves this estimate by giving
a linear rate of convergence as $\lambda(V)\to 1$.

\begin{thm}\label{Bazur}
Let $V$ be a nonzero finite-dimensional real Banach space. If
$\lambda(V)<22/21$, then
\begin{equation}\label{Bazurbound}
d(V,\ell_\infty^{\dim V})
\leq \frac{\lambda(V)}{22-21\lambda(V)}.
\end{equation}
\end{thm}
In particular, if $\lambda(V)\leq1+\varepsilon$, where
$0\leq\varepsilon<1/21$, then
\begin{equation}\label{BazurEpsilon}
d(V,\ell_\infty^{\dim V})
\leq\frac{1+\varepsilon}{1-21\varepsilon}
=1+\frac{22\varepsilon}{1-21\varepsilon}.
\end{equation}
Thus the bound has the expansion
$1+22\varepsilon+O(\varepsilon^2)$ as $\varepsilon\to0$.
Since $d(V,\ell_\infty^n)\geq\lambda(V)$, the linear order
in \eqref{BazurEpsilon} is optimal. 

Kobos \cite[Theorem~1.2]{Kobos} recently obtained a stability estimate
under a hypothesis involving only one-dimensional extensions.
If $\dim V=n$, $0<\varepsilon\leq(2560n)^{-1}$, and
$\lambda(V,Y)\leq1+\varepsilon$ for every $(n+1)$-dimensional
superspace $Y$ of $V$, then
$$
d(V,\ell_\infty^n)<1+14(n\varepsilon)^{1/3}.
$$
His theorem applies to both real and complex spaces. Under the stronger
assumption $\lambda(V)\leq1+\varepsilon$, our estimate gives
$1+O(\varepsilon)$ with constants independent of $n$ in the real case.

These estimates concern the $P_\lambda$ problem near $\lambda=1$.
The general question of bounding $d(V,\ell_\infty^{\dim V})$ by a
function of $\lambda(V)$ alone is discussed by Lassak and Szarek
\cite[Section~7.2.2, Problem~23]{LassakSzarek}.

The geometric constant in our argument suggests a sharper bound.
For an $n$-dimensional space $V$, where $n\geq2$, put
\begin{equation*}
S(V)=\min_{\|v_1\|=\cdots=\|v_n\|=1}
\max_{i<j}\max\{\|v_i+v_j\|,\|v_i-v_j\|\}.
\end{equation*}
No linear independence is required. The minimum exists by compactness.
Our construction gives $S(V)\leq21/11$ for subspaces of finite
coordinate spaces. We conjecture that the following optimal estimate
holds in every dimension.

\begin{conjecture}\label{sqrt2conjecture}
Every finite-dimensional real normed space $V$ of dimension at least
two satisfies
$$
S(V)\leq\sqrt2.
$$
\end{conjecture}

The parallelogram identity gives $S(\ell_2^n)=\sqrt2$ for $n\geq2$,
so the proposed constant cannot be decreased. For $n=2$, this is
Sch\"affer's constant \cite{Schaffer}. The question in higher dimensions is whether the
same bound can hold simultaneously for all pairs of $n$ unit vectors.

Makeev \cite[Section~4, Proposition~3]{Makeev} proved that every
three-dimensional real normed space contains three unit vectors for
which all pairwise sums and differences have the same norm, without
specifying that common value. He asked whether such a system exists
in every dimension and, more strongly, conjectured that this common
value can always be chosen to be $\sqrt2$. In
Section~\ref{sec:makeev} we give a simple counterexample to the
prescribed value $\sqrt2$ in every dimension $n\geq3$. The
same spaces satisfy $S(V)\leq\sqrt2$. This does not exclude
equal-norm systems with other common values, and in particular
does not contradict Makeev's three-dimensional theorem.

The proof begins in finite coordinate spaces.
Section~\ref{sec:projection} converts a pairwise bound on unit vectors
into a distance estimate  by constructing vectors with disjoint supports and applying a projection. 
Section~\ref{sec:geometry} constructs a system with constant $21/11$
in every $n$-dimensional subspace of $\ell_\infty^N$,
using John's decomposition and a selection lemma with weights
one and two.
Section~\ref{sec:general} then gives the estimate for arbitrary
finite-dimensional spaces by classical approximation.

We write $B_V$ and $S_V$ for the closed unit ball and
the unit sphere of $V$, respectively. Besides the
given norm $\|\cdot\|$, we consider the Euclidean norm
$|\cdot|$ on $V$ whose unit ball is the maximal-volume
ellipsoid contained in $B_V$. Its associated inner
product is denoted by $\langle\cdot,\cdot\rangle$.
In particular, this Euclidean norm need not be the
restriction of the standard Euclidean norm on
$\mathbb R^N$. An inequality involving $v_i\pm v_j$
is understood to hold for both choices of sign.

\section{Pairwise Norm Bounds and Projection Constants}\label{sec:projection}

We work throughout this section with subspaces of finite coordinate
spaces. The following proposition converts a pairwise estimate on
unit vectors into a Banach--Mazur bound.

\begin{prop}\label{konkwistador}
Let $V\subset\ell_\infty^N$ be a real subspace of dimension $n\geq1$.
Suppose that there exist $v^1,\ldots,v^n\in S_V$ such that
\begin{equation}\label{ociulalej}
\|v^i\pm v^j\|\leq c,
\qquad i\neq j,
\end{equation}
where $1\leq c<2$. If $P:\ell_\infty^N\to V$ is a projection
with $\|P\|\leq M<2/c$, then
\begin{equation*}
d(V,\ell_\infty^n)
\leq\frac{M(2-c)}{2-cM}.
\end{equation*}
\end{prop}

{\sc Proof.}
The scalar identity
$\max\{|s+t|,|s-t|\}=|s|+|t|$, valid for real $s,t$, turns
\eqref{ociulalej} into the coordinatewise bound
\begin{equation}\label{tullaihej}
|v^i_k|+|v^j_k|\leq c,
\qquad k\in[1:N],\quad i\neq j.
\end{equation}
For each $i\in[1:n]$, define $w^i\in\ell_\infty^N$ by
$$
w_k^i =
\begin{cases}
v_k^i - \operatorname{sgn}(v_k^i)\dfrac{c}{2},
& \text{whenever } |v_k^i| > \dfrac{c}{2}, \\[6pt]
0, & \text{otherwise}.
\end{cases}
$$
By \eqref{tullaihej} vectors $w^i$ have disjoint supports. Since $v^i\in S_V,$ $\|w^i\|_{\infty}=1-c/2.$ Consequently 
\begin{equation}\label{disjointupper}
\Big\|\sum_{j=1}^n a_jw^j\Big\|_\infty
\leq(1-c/2)\|a\|_\infty,
\qquad a\in\mathbb R^n.
\end{equation}
By construction, $|v_k^i-w_k^i|\leq c/2$ for every $i$ and $k$.
If $w_k^{j_0}\ne0$ for some $j_0\ne i$, then all other $w_k^j$
vanish, and \eqref{tullaihej} gives
$$
|v_k^i-w_k^i|+\sum_{j\ne i}|w_k^j|
=|v_k^i|+|v_k^{j_0}|-\frac{c}{2}
\leq\frac{c}{2}.
$$
The same inequality holds when the sum on the left is zero.
Consequently, for every $a\in\mathbb R^n$ and every $i$,
$$
\Big\|a_iv^i-\sum_{j=1}^n a_jw^j\Big\|_\infty
\leq(c/2)\|a\|_\infty.
$$
Now define the operator $T:\ell_\infty^n\longrightarrow V$ by
$$
\qquad Ta=P\Big(\sum_{j=1}^n a_jw^j\Big).
$$
Since $v^i\in S_V$ and $P|_{V}=id_V$, the preceding inequality implies
$$
|a_i|-\|Ta\|_\infty\leq\|a_iv_i-Ta\|_{\infty}\leq(Mc/2)\|a\|_\infty.
$$
Choosing $i$ such that $|a_i|=\|a\|_\infty,$ together with \eqref{disjointupper}, the latter yields
$$
(1-Mc/2)\|a\|_\infty
\leq\|Ta\|
\leq M(1-c/2)\|a\|_\infty.
$$
Since $Mc<2$, the operator $T$ is injective and, by equality of
dimensions, an isomorphism onto $V$. Therefore
$$
d(V,\ell_\infty^n)
\leq\|T\|\,\|T^{-1}\|
\leq\frac{M(2-c)}{2-cM}.
$$
\hfill$\square$
\medskip

\noindent Retain the assumptions of Proposition~\ref{konkwistador} on $V$ and the unit vectors.
Since $V\subset\ell_\infty^N$, we have
$\lambda(V,\ell_\infty^N)=\lambda(V)$.
Moreover, as $V$ is finite-dimensional, there exists a projection
$P:\ell_\infty^N\to V$ with $\|P\|=\lambda(V)$.
Thus, if $\lambda(V)<2/c$, Proposition~\ref{konkwistador} applied with
$M=\lambda(V)$ gives
\begin{equation}\label{no}
d(V,\ell_\infty^n)
\leq\frac{(2-c)\lambda(V)}{2-c\lambda(V)}.
\end{equation}
The proof of Proposition~\ref{konkwistador} follows the same basic idea as Daugavet's argument for norm-one projections in $C(K)$, see
\cite[Lemma~1 and the proof of Theorem~1]{Daugavet}. In both cases, the key is to control the values of projected functions at suitably chosen points. For norm-one projections, this leads to exact interpolation identities, whereas for projections of norm $M>1$, we obtain quantitative estimates instead.

\section{Pairwise Norm Bounds in Finite Coordinate Spaces}\label{sec:geometry}
We now establish the geometric ingredient needed in Proposition~\ref{konkwistador}. Our goal is to show that every $n$-dimensional subspace $V$ of $\ell_\infty^N$ contains $n$ unit vectors $v_1,\ldots,v_n$ satisfying
$
\|v_i\pm v_j\|\leq\frac{21}{11},
i\neq j,
$
with a constant independent of both $n$ and $N$. The vectors are not required to be linearly independent. The construction relies on John's decomposition, which provides a finite family of contact points satisfying an isotropy identity. The following lemma selects from this family points with controlled pairwise inner products and assigns them weights one or two, which determine how the selected points are used to construct the required unit vectors.

\begin{lemma}\label{otullaihej}
Let $C$ be a finite subset of the Euclidean unit sphere in
$\mathbb R^n$. Suppose that there are positive numbers
$\alpha_u$, $u\in C$, such that
\begin{equation}\label{eKanaka}
\sum_{u\in C}\alpha_u\langle h,u\rangle^2=|h|^2,
\qquad h\in\mathbb R^n.
\end{equation}
Then there exist distinct $u_1,\ldots,u_r\in C$ and weights
$k_1,\ldots,k_r\in\{1,2\}$ such that
\begin{equation}\label{selected}
\sum_{i=1}^r k_i=n,
\qquad
k_ik_j\langle u_i,u_j\rangle^2\leq\tfrac23
\quad\text{for }i\neq j.
\end{equation}
\end{lemma}
\noindent
{\sc Proof.}
Let $e_1,\ldots,e_n$ be an orthonormal basis. Summing
\eqref{eKanaka} with $h=e_j$, we obtain
$$
n=\sum_{j=1}^n\sum_{u\in C}\alpha_u\langle e_j,u\rangle^2
=\sum_{u\in C}\alpha_u|u|^2
=\sum_{u\in C}\alpha_u.
$$
Consider families of distinct $u_1,\ldots,u_r\in C$ with weights
$k_i\in\{1,2\}$ satisfying
$$
k_ik_j\langle u_i,u_j\rangle^2\leq\frac23\quad(i\neq j),
\qquad W:=\sum_{i=1}^r k_i\leq n.
$$
Such families exist, since we may take $r=1$ and $k_1=1$.
As $C$ is finite, choose one with $r$ maximal and,
among those with this value of $r$, with $W$ maximal.

Suppose that $W<n$. Applying \eqref{eKanaka} with $h=u_i,$ multiplying by $k_i$ and summing over $i,$ we obtain
$$
\sum_{u\in C}\alpha_u
\sum_{i=1}^r k_i\langle u_i,u\rangle^2
=\sum_{i=1}^r k_i\sum_{u\in C}\alpha_u
 \langle u_i,u\rangle^2
=\sum_{i=1}^r k_i=W<n=\sum_{u\in C}\alpha_u.
$$
Hence some $w\in C$ satisfies
\begin{equation}\label{average}
\sum_{i=1}^r k_i\langle u_i,w\rangle^2<1.
\end{equation}
In particular, $w$ is distinct from all the selected vectors,
since $w=u_j$ would make the left-hand side of \eqref{average}
at least $k_j\geq 1$.
First, suppose that for all $i\in [1:r]$ we have
$\langle u_i,w\rangle^2\leq\frac23.$
Replacing all the weights $k_i$ by one and adjoining $w$
with weight one, we obtain a family satisfying the pairwise
inequalities in \eqref{selected}. It contains $r+1$ vectors
and has total weight
$$
r+1\leq W+1\leq n,
$$
contradicting the maximality of $r$.

Thus, $\langle u_i,w\rangle^2>2/3$ for some $i$.
By \eqref{average}, we must have $k_i=1$, and
$$
k_j\langle u_j,w\rangle^2<\frac13
\qquad(j\neq i).
$$
Hence, replacing $u_i$ by $w$ with weight two, we obtain
a family satisfying the pairwise inequalities in
\eqref{selected}, with the same number of vectors and
total weight $W+1\leq n$. This contradicts the choice
of $W$ and consequently, $W=n$.
\hfill$\square$

\medskip
\begin{thm}\label{InductionQuitsTheProof}
Let $V\subset\ell_\infty^N$ be a real subspace of dimension $n\geq1$.
Then $V$ contains unit vectors $v_1,\ldots,v_n$ such that
$$
\|v_i\pm v_j\|\leq\frac{21}{11},
\qquad i\neq j.
$$
\end{thm}

\noindent{\sc Proof.}
Fix $N$ and argue by induction on $n=\dim V$.
The case $n=1$ is immediate. Suppose that $n\geq2$ and that
the assertion holds for $(n-1)$-dimensional subspaces of
$\ell_\infty^N$.
We first check whether a system in a hyperplane can be completed
by adjoining one vector. If there exist $u\in S_V$ and $f\in S_{V^*}$ with $f(u)=1$ such
that
$$
\|u\pm z\|\leq\frac{21}{11}
\qquad\text{for every }z\in S_V\cap\ker f,
$$
apply the induction hypothesis to $\ker f$, which is an
$(n-1)$-dimensional subspace of the same $\ell_\infty^N$,
and adjoin $u$. This is the only point at which induction enters the proof.
We may therefore assume that for every such pair $u,f$ there is
$z\in S_V\cap\ker f$ satisfying, after changing its sign if necessary,
\begin{equation}\label{oleanna}
\|u+z\|>\frac{21}{11}.
\end{equation}

Equip $V$ with the inner product for which the ellipsoid of maximal
volume contained in $B_V$ is the Euclidean unit ball, and use
orthonormal coordinates for this inner product. By John's
theorem, there is a finite set $C$ of contact points and positive
numbers $\alpha_u$, $u\in C$, such that
\begin{equation}\label{JKanaka}
|u|=\|u\|=1\quad(u\in C),
\qquad
\sum_{u\in C}\alpha_u\langle h,u\rangle^2=|h|^2
\quad(h\in\mathbb R^n),
\end{equation}
see \cite[Theorem~3.1]{Ball}. The inclusion of the Euclidean ball
in $B_V$ also gives
\begin{equation}\label{euclideanmajorant}
\|h\|\leq|h|,\qquad h\in V.
\end{equation}
By the latter, any norming functional at a contact point $u\in C$ 
with respect to $\|\cdot\|$ is also a norming functional at $u$ 
with respect to the Euclidean norm. By uniqueness,  $f(h)=\langle h,u\rangle$.

Applying the Lemma~\ref{otullaihej} to the contact set in \eqref{JKanaka} we
obtain $u_1,\ldots,u_r$ and $k_1,\ldots,k_r$ satisfying
\eqref{selected}. If $k_i=1$, retain $u_i$. If $k_i=2$, use
\eqref{oleanna} with the norming functional
$f_i(h)=\langle h,u_i\rangle$ to choose $z_i$ such that
$$
\|z_i\|=1,
\qquad \langle z_i,u_i\rangle=0,
\qquad \|u_i+z_i\|>\frac{21}{11}.
$$
Replace $u_i$ by the two unit vectors
\begin{equation}\label{replacement}
x_i=\frac{11u_i+5z_i}{\|11u_i+5z_i\|},
\qquad
y_i=\frac{44u_i-5z_i}{\|44u_i-5z_i\|}.
\end{equation}
Observe now that
\begin{equation}\label{ciulalej}
\begin{split}
15< 11\|u_i+z_i\|-6\|z_i\|  &\leq  \|11u_i+5z_i\|\leq 11\|u_i\|+5\|z_i\|=16\\
44= f_i(44u_i-5z_i) &\leq  \|44u_i-5z_i\|\leq 44\|u_i\|+5\|z_i\|=49
\end{split}
\end{equation}
Since
\begin{align*}
x_i+y_i
&=x_i+\frac{55u_i-(11u_i+5z_i)}
{\|44u_i-5z_i\|}
=\left(1-\frac{\|11u_i+5z_i\|}
{\|44u_i-5z_i\|}\right)x_i
+\frac{55u_i}{\|44u_i-5z_i\|},
\end{align*}
by \eqref{ciulalej},
$$
\|x_i+y_i\|
\leq 1+\frac{55-\|11u_i+5z_i\|}{\|44u_i-5z_i\|}
\leq 1+\frac{40}{44}
=\frac{21}{11}.
$$
Moreover, by \eqref{replacement},
\begin{align*}
x_i-y_i
&=\left(
\frac{11}{\|11u_i+5z_i\|}
-\frac{44}{\|44u_i-5z_i\|}
\right)u_i +\left(
\frac{5}{\|11u_i+5z_i\|}
+\frac{5}{\|44u_i-5z_i\|}
\right)z_i.
\end{align*}
Since by \eqref{ciulalej},
$4\|11u_i+5z_i\|>\|44u_i-5z_i\|$, we have
\begin{align*}
\|x_i-y_i\|
&\leq
\frac{44}{\|44u_i-5z_i\|}
-\frac{11}{\|11u_i+5z_i\|}
+\frac{5}{\|11u_i+5z_i\|}
+\frac{5}{\|44u_i-5z_i\|}\\
&=\frac{49}{\|44u_i-5z_i\|}
-\frac{6}{\|11u_i+5z_i\|} \leq\frac{49}{44}-\frac{6}{16}
=\frac{65}{88}<1.
\end{align*}
Let $i\neq j$. Depending on the values of $k_i$ and $k_j$,
we consider three cases. In each case, we use
\eqref{selected}, \eqref{euclideanmajorant} and \eqref{ciulalej}
to obtain the following estimates:
\begin{itemize}
\item $k_i=k_j=1$. Then
\begin{align*}
\|u_i\pm u_j\|
&\leq |u_i\pm u_j| \leq\sqrt{2+2|\langle u_i,u_j\rangle|} \leq\sqrt{2+2\sqrt{\frac23}}
<\sqrt{\frac{40}{11}}
<\frac{21}{11}.
\end{align*}

\item $k_i=1$ and $k_j=2$. Then
$|\langle u_i,u_j\rangle|\leq1/\sqrt3<3/5$.
Consequently,
\begin{align*}
\|u_i\pm x_j\|
&\leq
\Big|u_i\pm
\frac{11u_j}{\|11u_j+5z_j\|}\Big|
+\frac5{\|11u_j+5z_j\|} \leq
\sqrt{1+\frac{121}{225}
+\frac{22}{15}|\langle u_i,u_j\rangle|}
+\frac13\\
&\leq
\sqrt{1+\frac{121}{225}
+\frac{22}{15}\cdot\frac35}+\frac13 =\frac{\sqrt{544}+5}{15}<\frac{21}{11}
\end{align*}
and
\begin{align*}
\|u_i\pm y_j\|
&\leq
\Big|u_i\pm
\frac{44u_j}{\|44u_j-5z_j\|}\Big|
+\frac5{\|44u_j-5z_j\|} \leq
\sqrt{2+2|\langle u_i,u_j\rangle|}
+\frac5{44}\\
&\leq\sqrt{2+\frac65}+\frac5{44}
=\frac4{\sqrt5}+\frac5{44}
<\frac{21}{11}.
\end{align*}

\item $k_i=k_j=2$. Then
$|\langle u_i,u_j\rangle|\leq1/\sqrt6<9/22$.
Hence
\begin{align*}
\|x_i\pm x_j\|
&\leq
\Big|
\frac{11u_i}{\|11u_i+5z_i\|}
\pm\frac{11u_j}{\|11u_j+5z_j\|}
\Big| +
\frac5{\|11u_i+5z_i\|}
+\frac5{\|11u_j+5z_j\|}\\
&\leq
\sqrt{\frac{242}{225}
+\frac{242}{225}|\langle u_i,u_j\rangle|}
+\frac23 \leq
\sqrt{\frac{242}{225}
+\frac{242}{225}\cdot\frac9{22}}
+\frac23\\
&=\frac{\sqrt{341}+10}{15}
<\frac{21}{11},
\end{align*}
\begin{align*}
\|y_i\pm y_j\|
&\leq
\Big|
\frac{44u_i}{\|44u_i-5z_i\|}
\pm\frac{44u_j}{\|44u_j-5z_j\|}
\Big|+
\frac5{\|44u_i-5z_i\|}
+\frac5{\|44u_j-5z_j\|}\\
&\leq
\sqrt{2+2|\langle u_i,u_j\rangle|}
+\frac5{22}\leq
\sqrt{\frac{31}{11}}+\frac5{22}
<\frac{21}{11}
\end{align*}
and
\begin{align*}
\|x_i\pm y_j\|
&\leq
\Big|
\frac{11u_i}{\|11u_i+5z_i\|}
\pm\frac{44u_j}{\|44u_j-5z_j\|}
\Big|+
\frac5{\|11u_i+5z_i\|}
+\frac5{\|44u_j-5z_j\|}\\
&\leq
\sqrt{\frac{121}{225}+1
+\frac{22}{15}|\langle u_i,u_j\rangle|}
+\frac13+\frac5{44} \leq
\sqrt{\frac{121}{225}+1
+\frac{22}{15}\cdot\frac9{22}}
+\frac13+\frac5{44}\\
&=\frac{\sqrt{481}}{15}+\frac{59}{132} <\frac{481+22^2}{2\cdot22\cdot15}
+\frac{59}{132}
=\frac{21}{11}.
\end{align*}
\end{itemize}
Since the constructed system consists of exactly
$\sum_i k_i=n$ unit vectors, the proof is complete.
\hfill$\square$

\section{Main Result and some remarks}\label{sec:general}

We now pass to arbitrary finite-dimensional spaces.
Recall that for every $n$-dimensional real normed space $V$
and every $\delta>0$, there exist an integer $N\geq n$
and an $n$-dimensional subspace $W\subset\ell_\infty^N$
such that
$$
d(V,W)\leq1+\delta,
$$
see the proof of Theorem~9.14(ii) in \cite{Fabian}. We also use the inequality
\begin{equation}\label{projectionstability}
\lambda(W)\leq d(V,W)\lambda(V)
\end{equation}
for spaces of the same finite dimension, see
\cite[Section~III.B, Corollary~6]{Wojtaszczyk}.

For convenience, we recall the statement of
Theorem~\ref{Bazur}.

\medskip
\noindent{\bf Theorem~\ref{Bazur}.}
{\it Let $V$ be a nonzero finite-dimensional real Banach
space. If $\lambda(V)<22/21$, then
$$
d(V,\ell_\infty^{\dim V})
\leq\frac{\lambda(V)}{22-21\lambda(V)}.
$$}
In particular, if $\lambda(V)\leq1+\varepsilon$,
where $0\leq\varepsilon<1/21$, then
$$
d(V,\ell_\infty^{\dim V})
\leq\frac{1+\varepsilon}{1-21\varepsilon}
=1+\frac{22\varepsilon}{1-21\varepsilon}.
$$

\medskip
\noindent{\sc Proof.}
Put $n=\dim V$. First suppose that $V\subset\ell_\infty^N$.
By Theorem~\ref{InductionQuitsTheProof}, $V$ contains $n$ unit vectors
satisfying \eqref{ociulalej} with $c=21/11$.
Since $\lambda(V)<22/21=2/c$, by \eqref{no},
$$
d(V,\ell_\infty^n)
\leq\frac{(2-21/11)\lambda(V)}
{2-(21/11)\lambda(V)}
=\frac{\lambda(V)}{22-21\lambda(V)}.
$$

Now let $V$ be arbitrary. Fix $\delta>0$ such that
$21(1+\delta)\lambda(V)<22$ and choose an
$n$-dimensional subspace $W\subset\ell_\infty^N$
with $d(V,W)\leq1+\delta$. By \eqref{projectionstability},
$$
\lambda(W)\leq(1+\delta)\lambda(V)<\frac{22}{21}.
$$
and consequently \begin{align*}
d(V,\ell_\infty^n)
&\leq d(V,W)\,d(W,\ell_\infty^n)
\leq\frac{(1+\delta)\lambda(W)}
{22-21\lambda(W)}
\leq\frac{(1+\delta)^2\lambda(V)}
{22-21(1+\delta)\lambda(V)}.
\end{align*}
Letting $\delta\to0^+$, we obtain \eqref{Bazurbound}.
\hfill$\square$

\medskip

The argument above extends naturally to any uniform bound on the pairwise norms. 
Suppose that, for a fixed $n\geq1$ and $1\leq c<2$, every
$n$-dimensional subspace of $\ell_\infty^N$, for every $N\geq n$,
contains $n$ unit vectors satisfying \eqref{ociulalej}.
Applying the same approximation argument to \eqref{no}
then shows that every $n$-dimensional real Banach space $V$ with
$\lambda(V)\leq1+\varepsilon$ satisfies
$$
d(V,\ell_\infty^n)
\leq\frac{1+\varepsilon}
{1-\frac{c}{2-c}\varepsilon},
\qquad 0\leq\varepsilon<\frac{2-c}{c}.
$$
The coefficient of $\varepsilon$ at zero is $2/(2-c)$. Thus
decreasing $c$ improves both this coefficient and the interval on
which the estimate applies.

In particular, Conjecture~\ref{sqrt2conjecture} would give
\begin{equation}\label{sqrt2distance}
d(V,\ell_\infty^{\dim V})
\leq\frac{(\sqrt2-1)\lambda(V)}{\sqrt2-\lambda(V)},
\qquad \lambda(V)<\sqrt2.
\end{equation}
Equivalently, if $\lambda(V)\leq1+\varepsilon$, the conjectural bound is
$$
d(V,\ell_\infty^{\dim V})
\leq\frac{1+\varepsilon}{1-(1+\sqrt2)\varepsilon},
\qquad 0\leq\varepsilon<\sqrt2-1.
$$
Its expansion at zero is $1+(2+\sqrt2)\varepsilon+O(\varepsilon^2)$.

Under the same uniform hypothesis with $c=3/2$, the bound becomes
$$
d(V,\ell_\infty^n)
\leq\frac{\lambda(V)}{4-3\lambda(V)},
\qquad \lambda(V)<\frac43.
$$
This is the form of the estimate proved in \cite{DL} for subspaces
of $\ell_\infty^N$ of codimension one or two.
Proposition~\ref{konkwistador} derives the corresponding bound from
any such unit system in a finite coordinate space.
Theorem~\ref{InductionQuitsTheProof} supplies the constant $21/11$ uniformly
in both $n$ and $N$.

\section{A Counterexample to Makeev's Conjecture}\label{sec:makeev}

Makeev conjectured that every $n$-dimensional real normed space
contains unit vectors $v_1,\ldots,v_n$ such that
$$
\|v_i+v_j\|=\|v_i-v_j\|=\sqrt2
\qquad(i\neq j).
$$
The following example shows that the prescribed value $\sqrt2$
is impossible in general, already for $n=3$. This does not contradict Makeev's result in dimension three, where the common value is not prescribed.

\begin{thm}
For every $n\geq3$, there exists an $n$-dimensional real
normed space $V$, arbitrarily close to $\ell_2^n$ in
Banach--Mazur distance, such that $S(V)\leq\sqrt2$, but
there are no unit vectors $v_1,\ldots,v_n$ satisfying
$$
\|v_i+v_j\|=\|v_i-v_j\|=\sqrt2
\qquad (i\neq j).
$$
\end{thm}

\noindent{\sc Proof.}
For $t>0$, equip $\mathbb R^n$ with the norm
$$
\|x\|_t=\bigl(|x|_2^4+tx_1^4\bigr)^{1/4},
\qquad x=(x_1,\ldots,x_n).
$$
This is the $\ell_4$-sum of the Euclidean norm and the
seminorm $t^{1/4}|x_1|$.

Suppose that $v_1,\ldots,v_n$ are unit vectors satisfying
the asserted equalities. Define
$$
\Phi(x)=(|x|_2^2,\sqrt{t}\,x_1^2)\in\mathbb R^2.
$$
Clearly, $\Phi(x)$ belongs to the Euclidean unit circle
whenever $\|x\|_t=1$. Moreover, by the parallelogram identity,
$$
\Phi(x)+\Phi(y)
=\Phi\left(\frac{x+y}{\sqrt2}\right)
+\Phi\left(\frac{x-y}{\sqrt2}\right).
$$
If $x=v_i$ and $y=v_j$, where $i\neq j$, all four points
in the above identity lie on the unit circle in the first
quadrant. Since two points of this arc are uniquely
determined, up to order, by their sum, we obtain
$$
\{\Phi(x),\Phi(y)\}
=
\left\{
\Phi\left(\frac{x+y}{\sqrt2}\right),
\Phi\left(\frac{x-y}{\sqrt2}\right)
\right\}.
$$
Comparing the second coordinates yields
\begin{align*}
\sqrt2\max\{|x_1|,|y_1|\}
&=\max\{|x_1+y_1|,|x_1-y_1|\}\\
&=|x_1|+|y_1|.
\end{align*}

The preceding identity can be rewritten as
$$
\min\{|(v_i)_1|,|(v_j)_1|\}
=(\sqrt2-1)\max\{|(v_i)_1|,|(v_j)_1|\},
\qquad i\neq j.
$$
In particular, no two of the first coordinates can have
the same nonzero absolute value. On the other hand,
assuming without loss of generality that
$|(v_1)_1|=\max_{1\leq i\leq n}|(v_i)_1|$, we obtain
$$
|(v_2)_1|=\cdots=|(v_n)_1|
=(\sqrt2-1)|(v_1)_1|.
$$
Since $n\geq3$, this is only possible if
$(v_i)_1=0$ for every $i=1,\ldots,n$.

Consequently, all the vectors $v_i$ lie in the hyperplane
$x_1=0$, on which $\|\cdot\|_t=|\cdot|_2$.
The asserted equalities imply that they are orthonormal,
which is impossible in a space of dimension $n-1$.

On the other hand, the unit vectors
$$
w_1=(1+t)^{-1/4}e_1,\qquad w_j=e_j,\quad j=2,\ldots,n,
$$
satisfy
$$
\|w_1\pm w_j\|_t^4
=2+\frac{2}{\sqrt{1+t}}<4,\qquad j\geq2,
$$
and
$$
\|w_i\pm w_j\|_t^4=4,\qquad 2\leq i<j\leq n.
$$
Thus $S(V)\leq\sqrt2$. Finally, since
$$
|x|_2\leq\|x\|_t\leq(1+t)^{1/4}|x|_2,
$$
we have $d(V,\ell_2^n)\leq(1+t)^{1/4}\to1$
as $t\to0^+$.
\hfill$\square$

This example disproves the prescribed value $\sqrt2$ in Makeev's
conjecture, but it does not rule out a common value different from
$\sqrt2$. In particular, it does not conflict with Makeev's
three-dimensional theorem or with Conjecture~\ref{sqrt2conjecture}.

\medskip
\noindent\textbf{Declaration of generative AI and AI-assisted technologies in the manuscript preparation process}

\noindent During the preparation of this work, the authors used
ChatGPT (OpenAI) for literature searches, the exploration of possible
proof strategies, and the revision of the exposition. The authors
are responsible for the final content of the manuscript.

\end{document}